\documentclass[11pt]{article}
\usepackage[a4paper,margin=1in]{geometry}
\usepackage{amsmath,amssymb,amsthm}
\usepackage{tikz}
\usepackage{float}
\usepackage{url}
\newtheorem{theorem}{Theorem}
\newtheorem{lemma}[theorem]{Lemma}
\newtheorem{proposition}[theorem]{Proposition}
\newcommand{\dg}{^\circ}
\newcommand{\Tz}{T_0}
\newcommand{\To}{T_1}
\newcommand{\Tile}{\mathrm{Tile}}
\newcommand{\sq}{1.7320508}

\newcommand{\coords}{%
\coordinate (0) at (0,0);
\coordinate (1) at (4,0);
\coordinate (2) at (6,{-2*\sq});
\coordinate (3) at ({6+1.5*\sq},{1.5-2*\sq});
\coordinate (4) at ({6+3*\sq},{-2*\sq});
\coordinate (5) at ({8+3*\sq},0);
\coordinate (6) at ({6+3*\sq},{2*\sq});
\coordinate (7) at ({4+3*\sq},{4*\sq});
\coordinate (8) at ({3*\sq},{4*\sq});
\coordinate (9) at ({3*\sq},{3+4*\sq});
\coordinate (10) at ({1.5*\sq},{4.5+4*\sq});
\coordinate (11) at ({-2+1.5*\sq},{4.5+2*\sq});
\coordinate (12) at ({1.5*\sq},4.5);
\coordinate (13) at (0,3);
\coordinate (P) at ({-1+1.5*\sq},{4.5+\sq});
\coordinate (Q) at (5,\sq);
\coordinate (R) at ({6+1.5*\sq},{4.5-2*\sq});
\coordinate (S) at ({7+3*\sq},\sq);}
\tikzset{pent/.style={fill=blue!18,draw=black,line join=round},
  mirr/.style={fill=orange!28,draw=black,line join=round},
  hept/.style={fill=black!8,draw=black,line join=round},
  hmir/.style={fill=black!38,draw=black,line join=round},
  nbr/.style={fill=white,draw=black,dashed,line join=round},
  dot/.style={circle,fill=black,inner sep=1.1pt},
  every node/.style={font=\small}}

\title{An Aperiodic Set of Two Convex Polygons}
\author{Andrew Bayly\\[2pt]
\small Independent Researcher, San Francisco, CA, USA\\
\small \texttt{andrew.bayly@mac.com}\quad ORCID: 0009-0009-2307-2393}
\date{December 21, 2026}

\begin{document}
\maketitle

\begin{abstract}
\noindent
Croft, Falconer and Guy asked whether there is an aperiodic set of two, or even one, convex polygons with no matching rules. To our knowledge, the smallest
such sets known until now have three tiles. We give a set of two: a convex pentagon and a convex heptagon. They are obtained by cutting $\Tile(4,3)$, a member
of the family of aperiodic monotiles found by Smith, Myers, Kaplan and Goodman-Strauss, into four copies of the pentagon and one of the heptagon.
We prove that in every tiling by the two polygons the tiles group uniquely into copies of $\Tile(4,3)$.
This step uses only the angles and side lengths of the two polygons, and the aperiodicity of the pair then follows from that of $\Tile(4,3)$.
\end{abstract}

\section{Introduction}

A \emph{tiling} is a set of polygons (tiles) with pairwise disjoint interiors that covers the plane. A finite set of polygons is \emph{aperiodic} if
there are tilings by congruent copies of them, and no such tiling has a nonzero translation among its symmetries.
Throughout this paper copies may be rotated and reflected, there are no matching rules, and tiles need not meet edge to edge.

Croft, Falconer and Guy~\cite[Problem~C18]{CFG} noted that there is an aperiodic set of three convex polygons, and asked whether two, or even one, would be enough.
The set of three is due to Ammann. It consists of two pentagons and a hexagon, and comes from the Penrose rhombuses~\cite{GS,Sug16}.

More recently, Smith, Myers, Kaplan and Goodman-Strauss~\cite{SMKG} found a single aperiodic tile, the ``hat'', and a family $\Tile(a,b)$ that contains it.
These tiles are not convex, but cutting them into convex pieces is a natural way to look for small aperiodic sets.
Sugimoto~\cite{Sug24} cut $\Tile(1,1)$ in this way and obtained further sets of three convex polygons, in a setting where reflected tiles are not allowed.
He reports case analyses that support their aperiodicity, without claiming a complete proof, and he remarks that no aperiodic set of two convex polygons appears to be known.
D\v{z}uklevski~\cite{Dz} recently proved that the domino problem is undecidable for sets of convex polygons. He also cuts tiles into convex pieces and uses their angles and side lengths to force the pieces to
reassemble, but the number of tiles in his sets is not bounded.

We answer the question of Croft, Falconer and Guy for two polygons. An earlier version of this paper, with a computer-assisted proof of the same result, appeared in October 2026~\cite{Bay}.

\begin{theorem}\label{thm:main}
Let $\To$ and $\Tz$ be the convex pentagon and the convex heptagon defined in Section~\ref{sec:tiles}.
\begin{enumerate}\itemsep0pt
\item[\textup{(a)}] Every tiling by copies of $\To$ and $\Tz$ is obtained from a unique tiling by copies of $\Tile(4,3)$ by cutting each tile as in Figure~\ref{fig:cut}.
\item[\textup{(b)}] Tilings by copies of $\To$ and $\Tz$ exist, and none of them has a nonzero translational symmetry.
\end{enumerate}
Thus $\{\Tz,\To\}$ is an aperiodic set of two convex polygons.
\end{theorem}

\begin{figure}[t]
\centering
\begin{tikzpicture}[scale=0.175]
\input{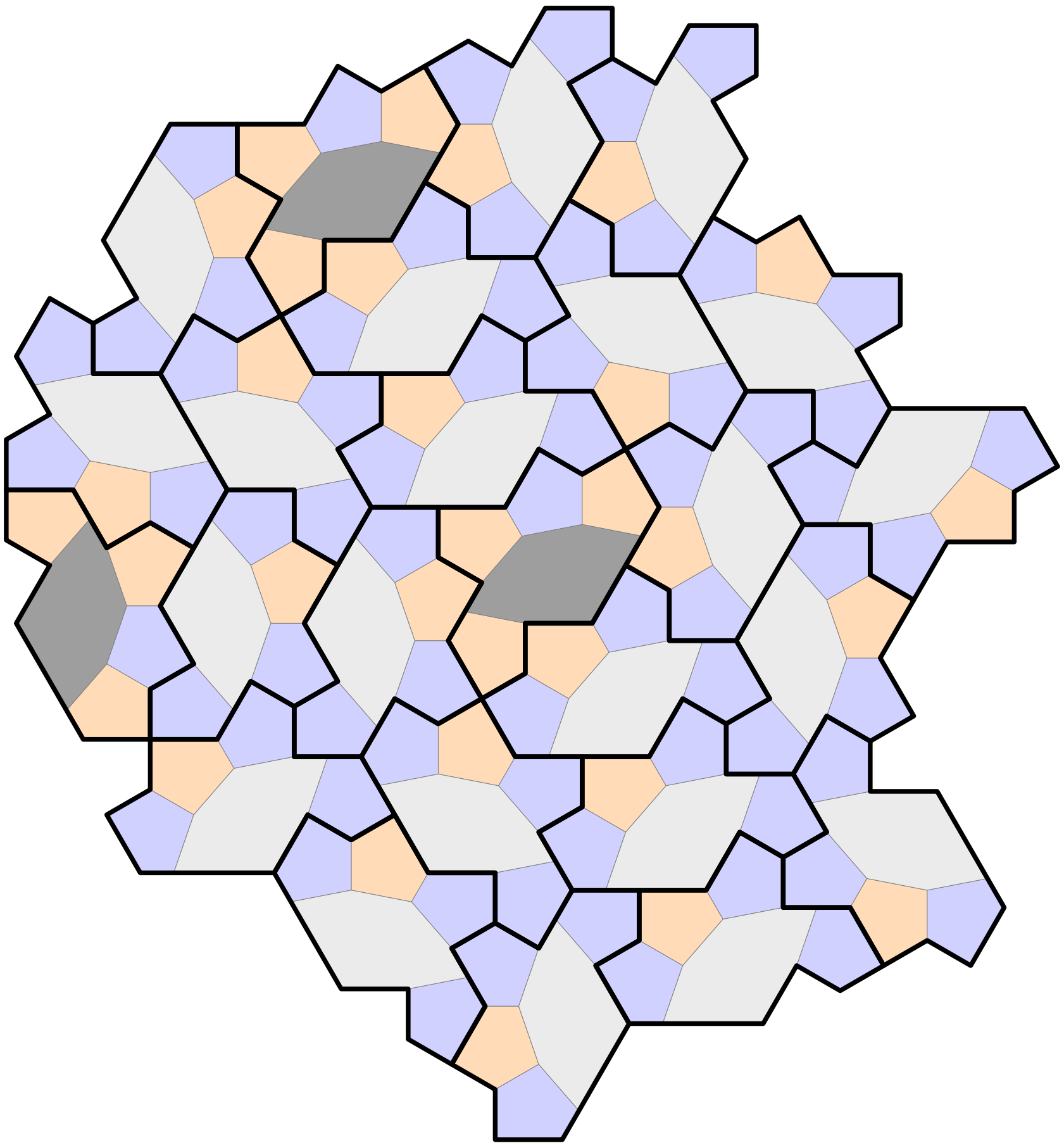}
\end{tikzpicture}
\caption{Part of a tiling by copies of $\To$ and $\Tz$. The thick lines outline 25 copies of $\Tile(4,3)$, each cut into four pentagons and a heptagon. The pentagon (blue) and the heptagon (light grey) also occur reflected (orange and
dark grey). The underlying tiling was generated with Kaplan's software~\cite{hatviz}.}
\label{fig:patch}
\end{figure}

Figure~\ref{fig:patch} shows part of such a tiling. Rao~\cite{Rao} has announced a computer-assisted proof that the known list of convex pentagons that tile the plane is complete. It would follow that no single convex polygon is aperiodic,
and then two is the smallest possible number.

\paragraph{Outline.} We first list all the ways in which corners of the two tiles can meet at a point (Section~\ref{sec:table}). This gives a simple test for which sides can lie against each other (Section~\ref{sec:edge}).
With these two tools we show that every heptagon is surrounded by four particular pentagons, which complete it to a copy of $\Tile(4,3)$ (Section~\ref{sec:force}), and that no pentagon is left over (Section~\ref{sec:stray}).
The theorem then follows from the aperiodicity of $\Tile(4,3)$ (Section~\ref{sec:end}).

\section{The two tiles}\label{sec:tiles}

$\Tile(a,b)$ is the polygon of Smith, Myers, Kaplan and Goodman-Strauss~\cite{SMKG}. It has vertices
$0,1,\dots,13$ with interior angles
\[
90\dg,240\dg,90\dg,240\dg,90\dg,120\dg,180\dg,120\dg,270\dg,120\dg,90\dg,120\dg,270\dg,120\dg
\]
and sides $0$--$1$, $1$--$2$, \dots, $13$--$0$ of lengths $a,a,b,b,a,a,a,a,b,b,a,a,b,b$.
We use $\Tile(4,3)$.

\begin{figure}[ht]
\centering
\begin{tikzpicture}[scale=0.56]
\coords
\draw[hept] (7)--(8)--(P)--(12)--(Q)--(R)--(S)--cycle;
\draw[pent] (0)--(1)--(Q)--(12)--(13)--cycle;
\draw[mirr] (1)--(2)--(3)--(R)--(Q)--cycle;
\draw[pent] (3)--(4)--(5)--(S)--(R)--cycle;
\draw[pent] (8)--(9)--(10)--(11)--(P)--cycle;
\foreach \n in {0,...,13,P,Q,R,S} \node[dot] at (\n) {};
\node[below left] at (0) {0}; \node[below left] at (1) {1}; \node[below] at (2) {2};
\node[below] at (3) {3}; \node[below] at (4) {4}; \node[right] at (5) {5}; \node[right] at (6) {6};
\node[above right] at (7) {7}; \node[above right] at (8) {8}; \node[right] at (9) {9};
\node[above] at (10) {10}; \node[left] at (11) {11}; \node[left=2pt] at (12) {12}; \node[left] at (13) {13};
\node[left] at (P) {$P$}; \node[above=2pt] at (Q) {$Q$}; \node[above=2pt] at (R) {$R$}; \node[right] at (S) {$S$};
\node at (2.3,2.2) {$A$}; \node at (6.7,-0.8) {$B$}; \node at (10.9,-0.6) {$C$};
\node at (2.7,8.6) {$D$}; \node at (7.2,4.4) {$H$};
\end{tikzpicture}
\qquad
\begin{tikzpicture}[scale=0.9]
\coords
\draw[pent] (0)--(1)--(Q)--(12)--(13)--cycle;
\node[below left] at (0) {$v$}; \node[below right] at (1) {$w$}; \node[right] at (Q) {$x$};
\node[above] at (12) {$y$}; \node[left] at (13) {$z$};
\node[below] at (2,0) {$4$}; \node[right] at (4.5,0.8) {$2$}; \node[above right] at (3.8,3.1) {$\ell$};
\node[above left] at (1.4,3.7) {$3$}; \node[left] at (0,1.5) {$3$};
\node[above right=1pt] at (0) {$90\dg$}; \node[above left=1pt] at (1) {$120\dg$};
\node[left=5pt] at (Q) {$\theta$}; \node[below=6pt] at (12) {$\varphi$}; \node[below right=0pt] at (13) {$120\dg$};
\end{tikzpicture}
\caption{Left: $\Tile(4,3)$ cut into four pentagons and a heptagon. $B$ is the mirror image of the other pentagons.
Right: the names of the corners of the pentagon, its side lengths and its angles.}
\label{fig:cut}
\end{figure}
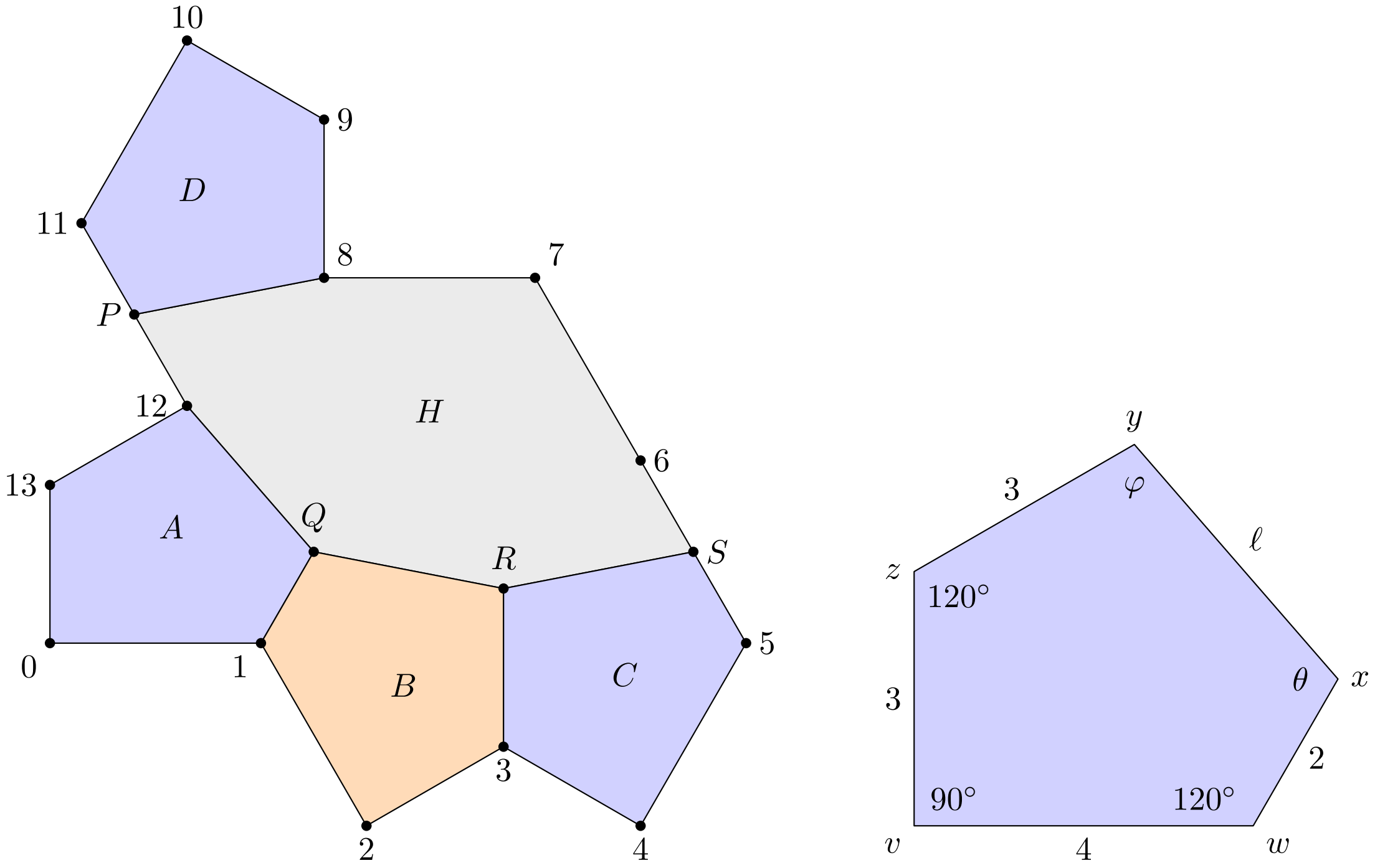

\paragraph{The cuts.} Let $P$ be the midpoint of side $11$--$12$, so $|11\,P|=|P\,12|=2$. Let $Q$ be the point at
distance $2$ from vertex $1$ on the bisector of the interior angle at $1$. Let $R$ be the reflection of vertex $12$ in the line
$1Q$, and $S$ the reflection of $Q$ in the line $3R$. Cutting along $8P$, $12\,Q$, $1Q$, $QR$, $3R$ and $RS$
gives four pentagons and a heptagon (Figure~\ref{fig:cut}):
\begin{gather*}
A=[0,1,Q,12,13],\quad B=[2,1,Q,R,3],\quad C=[4,5,S,R,3],\quad D=[10,11,P,8,9],\\
H=[7,8,P,12,Q,R,S].
\end{gather*}
Coordinates are given in Table~\ref{tab:coords}. We set $\To=A$ and $\Tz=H$.

\begin{table}[ht]
\centering\small
\renewcommand{\arraystretch}{1.15}
\begin{tabular}{cl@{\qquad}cl@{\qquad}cl}
0 & $(0,\,0)$ & 6 & $(6+3\sqrt3,\,2\sqrt3)$ & 12 & $(\tfrac32\sqrt3,\,\tfrac92)$\\
1 & $(4,\,0)$ & 7 & $(4+3\sqrt3,\,4\sqrt3)$ & 13 & $(0,\,3)$\\
2 & $(6,\,-2\sqrt3)$ & 8 & $(3\sqrt3,\,4\sqrt3)$ & $P$ & $(-1+\tfrac32\sqrt3,\,\tfrac92+\sqrt3)$\\
3 & $(6+\tfrac32\sqrt3,\,\tfrac32-2\sqrt3)$ & 9 & $(3\sqrt3,\,3+4\sqrt3)$ & $Q$ & $(5,\,\sqrt3)$\\
4 & $(6+3\sqrt3,\,-2\sqrt3)$ & 10 & $(\tfrac32\sqrt3,\,\tfrac92+4\sqrt3)$ & $R$ & $(6+\tfrac32\sqrt3,\,\tfrac92-2\sqrt3)$\\
5 & $(8+3\sqrt3,\,0)$ & 11 & $(-2+\tfrac32\sqrt3,\,\tfrac92+2\sqrt3)$ & $S$ & $(7+3\sqrt3,\,\sqrt3)$
\end{tabular}
\caption{Coordinates of the vertices of $\Tile(4,3)$ and of the cut points.}
\label{tab:coords}
\end{table}

\paragraph{Notation.} Name the corners of a pentagon $v,w,x,y,z$, in the order in which $0,1,Q,12,13$ occur in $A$.
Let $\ell=|xy|$, let $\theta$ be the angle at $x$ and $\varphi$ the angle at $y$. From Table~\ref{tab:coords},
\[
\ell^2=55-24\sqrt3,\quad \ell\approx3.665,\qquad
\cos\theta=\frac{4-3\sqrt3}{\ell},\quad \theta\approx109.05\dg .
\]

\begin{lemma}\label{lem:pieces}
$A,B,C,D$ are congruent, with corners $v,w,x,y,z$ in the order listed above. The sides and angles of the two tiles are
\begin{center}\footnotesize
\renewcommand{\arraystretch}{1.2}
\begin{tabular}{l@{\ \ }l@{\quad}l}
& sides & angles\\
$\To$ & $vw=4,\ wx=2,\ xy=\ell,\ yz=3,\ zv=3$ & $v=90\dg,\ w=120\dg,\ x=\theta,\ y=\varphi=210\dg-\theta,\ z=120\dg$\\
$\Tz$ & $7\text{--}8=4,\ 8\text{--}P=\ell,\ P\text{--}12=2,$ & $7=120\dg,\ 8=12=60\dg+\theta,\ P=S=180\dg-\theta,$\\
 & $12\text{--}Q=Q\text{--}R=R\text{--}S=\ell,\ S\text{--}7=6$ & $Q=360\dg-2\theta,\ R=2\theta-60\dg$
\end{tabular}
\end{center}
Both tiles are convex.
\end{lemma}

\begin{proof}
The line $1Q$ bisects the angle of $240\dg$ at $1$. The sides from $1$ to $0$ and from $1$ to $2$ both have length $4$, the angles at $0$ and $2$ are both $90\dg$,
and the sides $0$--$13$ and $2$--$3$ both have length $3$. So reflection in $1Q$ takes $0$ to $2$ and $13$ to $3$, and it takes $12$ to $R$ by definition. Hence $B$ is the mirror image of $A$.
In particular $B$ has angle $120\dg$ at $3$, half of the angle of $240\dg$ there, so the line $3R$ bisects that angle.
Reflection in $3R$ therefore takes $2,1$ to $4,5$ in the same way, and it takes $Q$ to $S$. So $C$ is the mirror image of $B$, and
$S$ lies on side $5$--$6$ at distance $2$ from $5$. Finally, the path $P,11,10,9,8$ has the same side lengths $2,4,3,3$ and the same angles $120\dg,90\dg,120\dg$, with the
same turning direction, as the path $Q,1,0,13,12$. So $D$ is congruent to $A$.

The angles of a pentagon sum to $540\dg$, so $\varphi=210\dg-\theta$. Each angle of $H$ is what remains after the pentagons are removed:
$360\dg-2\theta$ at the interior point $Q$ (where $A$ and $B$ have their corners $x$); $360\dg-2\varphi=2\theta-60\dg$ at the interior point $R$
(corners $y$ of $B$ and $C$); $180\dg-\theta$ at $P$ and $S$ (corners $x$ of $D$ and $C$); and $270\dg-\varphi=60\dg+\theta$ at $8$ and $12$
(corners $y$ of $D$ and $A$). The side lengths of $H$ follow from $|8P|=|12\,Q|=|QR|=|RS|=|xy|$ and from the fact that $S$ is at distance $2$ from $5$ on the segment from $5$ to $7$, which has length $8$.
Since $90\dg<\theta<120\dg$, every angle is less than $180\dg$.
\end{proof}

We shall use one more consequence: in $\Tile(4,3)$, \emph{each of the four pentagons shares its whole side $xy$ with the heptagon},
namely $12\,Q$, $QR$, $RS$ and $8P$ for $A,B,C,D$.

\section{The angle table}\label{sec:table}

Let $X$ be a tiling by copies of $\To$ and $\Tz$. Every tile has one of two areas and one of two diameters, so a bounded region meets only finitely many tiles.
Let $p$ be a corner of some tile of $X$. Around $p$ the angles of the tiles containing $p$ add up to $360\dg$. A tile that has $p$ in the
interior of a side takes up $180\dg$, and there is at most one such tile, because the corner also needs room. Hence
\begin{quote}
\emph{the corners that meet at $p$ have total angle $180\dg$ if $p$ lies in the interior of a side of some tile, and $360\dg$ if not.}
\end{quote}

\begin{lemma}\label{lem:irr}
$\theta$ is not a rational number of degrees.
\end{lemma}
\begin{proof}
Let $t=2\cos2\theta$. Since $\cos2\theta=2\cos^2\theta-1$ and
\[
\cos^2\theta=\frac{(4-3\sqrt3)^2}{\ell^2}=\frac{43-24\sqrt3}{55-24\sqrt3}=\frac{637-288\sqrt3}{1297},
\qquad\text{we have}\qquad
t=\frac{-46-1152\sqrt3}{1297}.
\]
So $t$ is irrational, and it is a root of $M(x)=1297x^2+92x-3068$, whose coefficients have no common factor.

Suppose that $\theta$ is a rational number of degrees. Then so is $\alpha=2\theta$, and some multiple $n\alpha$ with $n\ge1$ is a whole number of turns.
For $k\ge0$ put $t_k=2\cos k\alpha$, so that $t_0=2$ and $t_1=t$. The identity $\cos(A+B)+\cos(A-B)=2\cos A\cos B$ with $A=k\alpha$ and $B=\alpha$ gives
\[
t_{k+1}=t\,t_k-t_{k-1}\qquad(k\ge1).
\]
By induction, for $k\ge1$, $t_k$ is a polynomial in $t$ with integer coefficients and leading term $t^k$. Since $t_n=2$, it follows that $t$ is a root of a
polynomial $p(x)$ with integer coefficients and leading coefficient $1$.

Divide $p$ by $M$ over the rational numbers. The remainder has the form $ux+v$ with $u,v$ rational, and $ut+v=0$. Since $t$ is irrational, $u=0$ and hence $v=0$. So $M$ divides $p$.
The coefficients of $M$ have no common factor, so by Gauss's lemma \cite[Section~12.3]{Artin} the quotient $p/M$ has integer coefficients. So $1297$ divides the leading coefficient of $p$, which is $1$: a contradiction.
\end{proof}

We use Lemma~\ref{lem:irr} in the following way. If $c+m\theta$ is a whole number of degrees, where $c$ and $m$ are integers, then $m=0$.

\begin{lemma}[Angle table]\label{lem:table}
The only ways in which corners of the tiles can add up to $180\dg$ or $360\dg$ are those in Table~\ref{tab:angles}.
\end{lemma}

\begin{table}[H]
\centering\small
\renewcommand{\arraystretch}{1.1}
\begin{tabular}{lll}
& corners & angles (approximate)\\\hline
$180\dg$ & (i) $v,v$ & $90+90$\\
 & (ii) $x$ and one of $P,S$ & $109.05+70.95$\\\hline
$360\dg$ & (iii) $v,v,v,v$ & $90+90+90+90$\\
 & (iv) three corners, each $w$, $z$ or $7$ & $120+120+120$\\
 & (v) $y$, $v$ and one of $8,12$ & $100.95+90+169.05$\\
 & (vi) one of $8,12$, one of $P,S$, one of $w,z,7$ & $169.05+70.95+120$\\
 & (vii) $x,x,Q$ & $109.05+109.05+141.90$\\
 & (viii) $y,y,R$ & $100.95+100.95+158.10$\\
 & (ix) $x,v,v$ and one of $P,S$ & $109.05+90+90+70.95$\\
 & (x) $x,x$ and two corners, each $P$ or $S$ & $109.05+109.05+70.95+70.95$
\end{tabular}
\caption{All combinations of corners with total angle $180\dg$ or $360\dg$. Letters $v,\dots,z$ are corners of pentagons; $7,8,P,12,Q,R,S$ are corners of heptagons.}
\label{tab:angles}
\end{table}

\begin{proof}
Write each angle as $c+m\theta$, with $c$ in degrees and $m$ an integer:
\begin{center}
\begin{tabular}{c|c@{\quad}c|c@{\quad}c@{\quad}c|c@{\quad}c@{\quad}c}
 & $v$ & $w,z,7$ & $x$ & $8,12$ & $R$ & $y$ & $P,S$ & $Q$\\\hline
$c$ & $90$ & $120$ & $0$ & $60$ & $-60$ & $210$ & $180$ & $360$\\
$m$ & $0$ & $0$ & $1$ & $1$ & $2$ & $-1$ & $-1$ & $-2$
\end{tabular}
\end{center}
By Lemma~\ref{lem:irr}, a sum equal to $180\dg$ or $360\dg$ must have $\sum m=0$, and then $\sum c$ is $180$ or $360$.
Let $k$ be the sum of the positive values of $m$ that occur, so the negative values sum to $-k$.

The corners with $m>0$ contribute at least $-30k$ to $\sum c$ and those with $m<0$ at least $180k$. So $\sum c\ge150k$, which gives $k\le2$.
The corners with $m=0$ contribute a sum of $90$s and $120$s; among the numbers up to $360$, these are
$0,90,120,180=90+90,\ 210,240,270,300,330$ and $360$, where $360$ is $4\cdot90$ or $3\cdot120$ only.

\emph{Case $k=0$.} The total $180$ gives (i), and $360$ gives (iii) and (iv).

\emph{Case $k=1$.} There is one corner from $\{x;\ 8,12\}$ and one from $\{y;\ P,S\}$.
\begin{itemize}\itemsep0pt
\item $x$ and $P$ or $S$: $180$. This is (ii), or with a further $180=90+90$ it is (ix).
\item $x$ and $y$: $210$. A further $150$ is impossible.
\item $8$ or $12$, and $P$ or $S$: $240$. A further $120$ gives (vi).
\item $8$ or $12$, and $y$: $270$. A further $90$ gives (v).
\end{itemize}

\emph{Case $k=2$.} The corners with $m>0$ contribute $0$ ($x,x$), $60$ ($x$ with $8$ or $12$), $120$ (two of $8,12$) or $-60$ ($R$).
Those with $m<0$ contribute $420$ ($y,y$), $390$ ($y$ with $P$ or $S$), or $360$ (two of $P,S$; or $Q$).
The total is at least $300$, so it must be $360$. With $x,x$ only $360$ is possible, giving (vii) and (x). With contribution $60$ or $120$ the total is at least $420$. With $R$, the totals are $360$, $330$
and $300$. The first is (viii), and the others would need a further $30$ or $60$, which is impossible.
\end{proof}

\section{The edge test}\label{sec:edge}

\begin{lemma}[Edge test]\label{lem:edge}
Let two tiles of $X$ lie on opposite sides of a line, with a side of each along that line, and suppose that these two sides start at the same point and run in the
same direction. If one side is shorter, then the corner at the far end of the shorter side is $v$, $x$, $P$ or $S$. In particular it is not $w$, $y$ or $z$.
\end{lemma}
\begin{proof}
The far end of the shorter side is a corner lying in the interior of the longer side. So the corners meeting there have total angle $180\dg$,
and by Table~\ref{tab:angles} each of them is $v$, $x$, $P$ or $S$.
\end{proof}

The typical use is this. A pentagon corner $x$ has sides $xw$ and $xy$, of lengths $2$ and $\ell$. If the pentagon lies against a side of length $\ell$ starting at $x$,
then it cannot be $xw$ that lies there, since $2<\ell$ and the far corner is $w$ (Figure~\ref{fig:force}, left). So it is $xy$, and the two sides match exactly. Likewise a corner $y$ has sides $yz$ and $yx$, of lengths $3$ and $\ell$,
and since $3<\ell$ and the far corner of $yz$ is $z$, it must be $yx$ that lies against a side of length $\ell$ starting at $y$.

\section{Each heptagon forces four pentagons}\label{sec:force}

\begin{proposition}\label{prop:force}
Let $H$ be a heptagon of $X$. Then $X$ contains the four pentagons $A,B,C,D$ placed around $H$ as in Figure~\ref{fig:cut}
\textup{(}or its mirror image, if $H$ is reflected\textup{)}. Together the five tiles form a copy of $\Tile(4,3)$.
\end{proposition}

\begin{figure}[ht]
\centering
\begin{tikzpicture}[scale=0.5]
\coords
\draw[hept] (7)--(8)--(P)--(12)--(Q)--(R)--(S)--cycle;
\draw[nbr] (Q)--(3.688,3.241)--(-0.238,2.482)--(0.332,-0.462)--(3.168,-1.441)--cycle;
\draw[line width=1.6pt] (Q)--(3.688,3.241);
\node[dot] at (3.688,3.241) {}; \node[dot] at (Q) {}; \node[dot] at (12) {};
\node[above right=-1pt] at (3.688,3.241) {$w$};
\node[above right=0pt] at (Q) {$Q$}; \node[below=4pt] at (Q) {$x$}; \node[left=1pt] at (12) {12};
\node at (1.7,1) {wrong}; \node at (7.2,4.4) {$H$};
\end{tikzpicture}
\qquad
\begin{tikzpicture}[scale=0.5]
\coords
\draw[hept] (7)--(8)--(P)--(12)--(Q)--(R)--(S)--cycle;
\draw[pent] (0)--(1)--(Q)--(12)--(13)--cycle;
\draw[nbr] (12)--(0.598,7.964)--(-1.402,7.964)--(-2.598,4.5)--(13)--cycle;
\draw[pent] (8)--(9)--(10)--(11)--(P)--cycle;
\foreach \n in {8,P,12,Q} \node[dot] at (\n) {};
\node[above right] at (8) {8}; \node at ([xshift=-19pt,yshift=-7pt]P) {$P$}; \node[right=3pt] at (12) {12}; \node[above right=1pt] at (Q) {$Q$};
\node at (2.3,2.2) {$A$}; \node at (-0.7,5.9) {$E$}; \node at (2.7,8.6) {$D$}; \node at (7.2,4.4) {$H$};
\end{tikzpicture}
\caption{Left: the edge test. If the side $xw$ (thick) lay along $Q\,12$, the $120\dg$ corner $w$ would sit in the interior of that side, and a gap of $60\dg$ would remain.
Right: the neighbour $E$ at vertex $12$ runs past $P$ and so forces $D$. One of the two possible positions of $E$ is shown.}
\label{fig:force}
\end{figure}
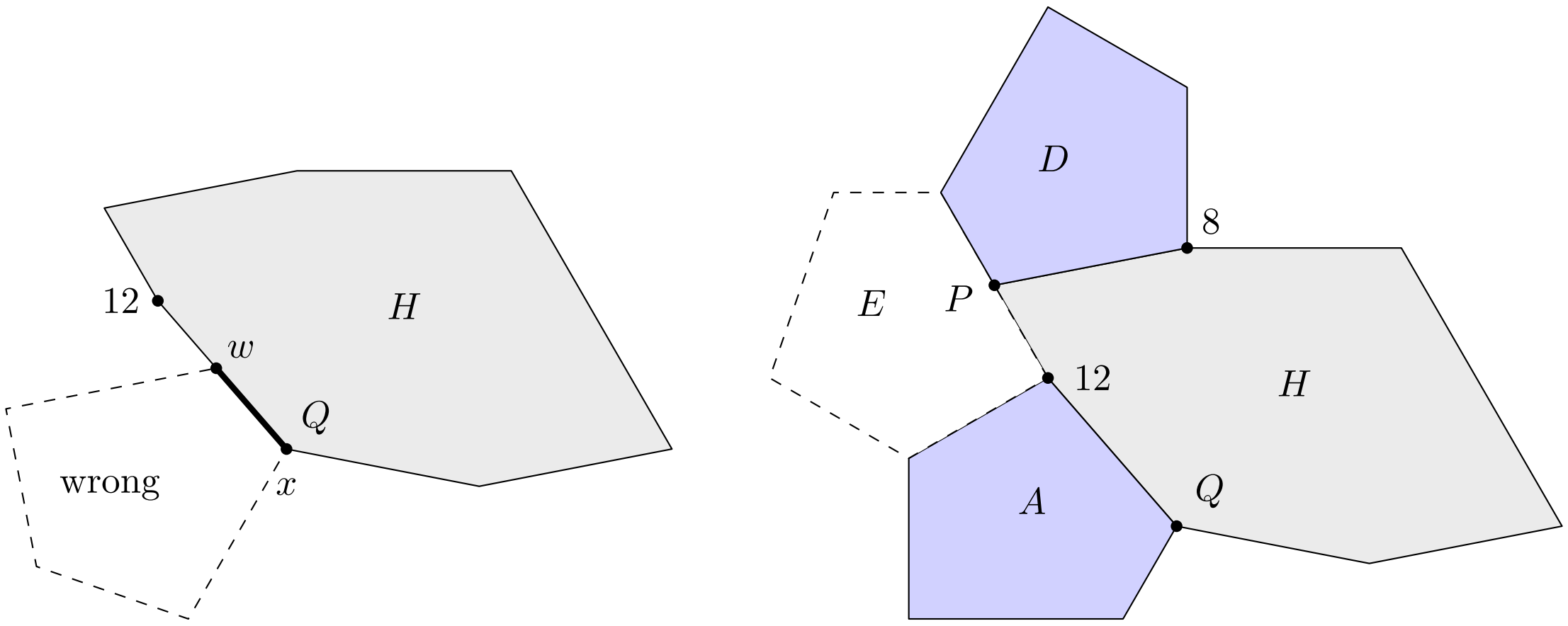

\begin{proof}
By symmetry we may assume that $H$ is not reflected. A pentagon with its side $xy$ on a given segment, with given ends for $x$ and $y$, and on a given side of it, is completely determined.
So it is enough to show that $X$ contains pentagons outside $H$ whose sides $xy$ are the sides $12\,Q$, $QR$, $RS$ and $8P$ of $H$, with $x$ at $Q$, $Q$, $S$ and $P$ respectively.

\emph{$A$ and $B$.} The corner $Q$ of $H$ occurs only in row (vii) of Table~\ref{tab:angles}. So exactly two other tiles meet at $Q$, both pentagons with corner $x$ there.
One lies against the side $Q\,12$ of $H$ and the other against $QR$. Both sides have length $\ell$, so by the edge test each pentagon has its side $xy$ there. These are $A$ and $B$.

\emph{$C$.} The corner $R$ of $H$ occurs only in row (viii). So exactly two other tiles meet at $R$, both pentagons with corner $y$ there. One of them lies against the side $RS$ of $H$, which has
length $\ell$. By the edge test its side $yx$ lies there, with $x$ at $S$. This is $C$.

\emph{$D$.} At vertex $12$, the heptagon has its corner $12$ and $A$ has its corner $y$. By Table~\ref{tab:angles} this is row (v), so exactly one more tile $E$ meets there, a pentagon with corner $v$.
It fills the angle between $A$ and $H$, so one of its sides runs from $12$ along the side $12\,P$ of $H$ (Figure~\ref{fig:force}, right). The sides at $v$ have lengths $3$ and $4$, while $|12\,P|=2$.
So $P$ lies in the interior of a side of $E$, and the corners at $P$ have total angle $180\dg$. One of them is the corner $P$ of $H$, so by row (ii) the only other one is
the corner $x$ of a pentagon. This pentagon lies against the side $P8$ of $H$, which has length $\ell$, so by the edge test its side $xy$ lies there. This is $D$.
\end{proof}

We call these five tiles the \emph{group} of $H$. The neighbour $E$ touches $H$ but is not in its group.

\section{No stray pentagons}\label{sec:stray}

\begin{proposition}\label{prop:stray}
Every tile of $X$ belongs to exactly one group.
\end{proposition}
\begin{proof}
Each group contains one heptagon, so this is clear for heptagons.

\emph{At most one group.} In every group that contains a pentagon $t$, the side $xy$ of $t$ is a whole side of the heptagon of that group, which lies on the other side of it from $t$. Two different heptagons with this same side, on the same side of it, would overlap. So $t$ determines the heptagon, and hence the group.

\emph{At least one group.} Let $t$ be a pentagon and let $p$ be the position of its corner $x$. Every row of Table~\ref{tab:angles} that contains $x$ also contains $P$, $S$ or $Q$. So some heptagon has its corner $P$, $S$ or $Q$ at $p$.
By Proposition~\ref{prop:force}, the group of a heptagon has exactly one pentagon with corner $x$ at its corner $P$ (namely $D$), exactly one at $S$ (namely $C$), and exactly two at $Q$ (namely $A$ and $B$). Now compare this with the rows that contain $x$.
\begin{itemize}\itemsep0pt
\item Rows (ii) and (ix): there is one corner $x$ and one corner $P$ or $S$. The group of that heptagon has a pentagon with corner $x$ at $p$, so this pentagon is $t$.
\item Row (vii): there are two corners $x$ and one corner $Q$. The group of that heptagon supplies both, so $t$ is one of them.
\item Row (x): there are two corners $x$ and two corners $P$ or $S$. These last two belong to different heptagons, since a convex polygon has only one corner at $p$. Each of the two groups supplies a pentagon with corner $x$ at $p$, and the two
pentagons are different, because no pentagon is in two groups. So they account for both corners $x$, and $t$ is one of them.
\end{itemize}
In every case $t$ belongs to a group.
\end{proof}

\section{Proof of Theorem~\ref{thm:main}}\label{sec:end}

\emph{Part \textup{(a)}.} Let $X$ be a tiling by copies of $\To$ and $\Tz$. By Propositions~\ref{prop:force} and~\ref{prop:stray}, the groups partition the tiles of $X$, and the union of each group is a copy of $\Tile(4,3)$, cut as in Figure~\ref{fig:cut}.
So these unions form a tiling $Y$ by copies of $\Tile(4,3)$, and cutting the tiles of $Y$ gives $X$. Conversely, suppose that cutting the tiles of some tiling $Y'$ by copies of $\Tile(4,3)$ gives $X$. The heptagon of a tile of $Y'$ determines the positions of the other four pieces,
so the five pieces of that tile are the group of the heptagon. Hence $Y'=Y$.

\emph{Part \textup{(b)}.} Smith, Myers, Kaplan and Goodman-Strauss proved that $\Tile(a,b)$ is aperiodic for all positive $a\neq b$: it tiles the plane, and no tiling by copies of it, with reflections allowed, has a nonzero translational symmetry
\cite[Theorem~1.1 and Section~6]{SMKG}. In particular this holds for $\Tile(4,3)$. Cutting every tile of a tiling by $\Tile(4,3)$ into its five pieces gives a tiling by copies of $\To$ and $\Tz$, so such tilings exist.

Suppose that a tiling $X$ by copies of $\To$ and $\Tz$ is mapped to itself by a nonzero translation $\tau$, and let $Y$ be the tiling from part (a). Then $\tau(Y)$ is a tiling by copies of $\Tile(4,3)$, and cutting its tiles gives $\tau(X)=X$.
By the uniqueness in part (a), $\tau(Y)=Y$. This contradicts the aperiodicity of $\Tile(4,3)$. \qed

\section{Concluding remarks}

\paragraph{Other parameters.} The proof uses little that is special to $\Tile(4,3)$ and to the choice of $Q$ at distance $2$ from vertex $1$. Apart from the irrationality of $\theta$, it needs only a few inequalities between side lengths.
We therefore expect the same argument to give infinitely many such pairs. We have not worked out the precise conditions, and do not claim this here. Elkin~\cite{Elkin} reports an independent geometric argument for the same construction, covering a two-parameter family of side lengths that includes the pair given here.

\paragraph{Reflections.} Both tiles occur in both orientations in every tiling by copies of $\To$ and $\Tz$, because every tiling by the tiles $\Tile(a,b)$ considered here contains reflected tiles~\cite{SMKG}. Smith et al.\ also found a tile that is aperiodic without
reflections~\cite{SMKG2}. Is there an aperiodic set of two convex polygons that does not need them?

\section*{Declarations}

\paragraph{Use of AI.} The author used Claude (Anthropic) throughout this work. Claude proposed the main lines of the proof given here, which were then developed in discussion with the author, who suggested the form of the edge test in Section~\ref{sec:edge}. Claude also drafted the text and the figures.
The author has checked the argument and takes full responsibility for the content.

\paragraph{Funding and competing interests.} The author received no funding for this work and has no competing interests to declare.

\end{document}